\documentclass[11pt,reqno]{amsart}
\usepackage[T1]{fontenc}
\usepackage{amsmath,amssymb,amsthm,lmodern}
\usepackage{mathtools}
\usepackage[margin=1in]{geometry}
\usepackage[expansion=false]{microtype}
\usepackage{tikz-cd}
\usepackage{hyperref}
\hypersetup{hidelinks,pdftitle={Tilting bundles on blowups along smooth centers},pdfauthor={Parsa Bakhtary}}
\theoremstyle{plain}
\newtheorem{theorem}{Theorem}[section]
\newtheorem{lemma}[theorem]{Lemma}
\newtheorem{corollary}[theorem]{Corollary}
\newtheorem{conjecture}[theorem]{Conjecture}
\theoremstyle{remark}
\newtheorem{remark}[theorem]{Remark}
\theoremstyle{definition}
\newtheorem{question}[theorem]{Question}
\newcommand{\PP}{\mathbb{P}}
\newcommand{\OO}{\mathcal{O}}
\newcommand{\cA}{\mathcal{A}}
\newcommand{\cC}{\mathcal{C}}
\newcommand{\cP}{\mathcal{P}}
\newcommand{\cQ}{\mathcal{Q}}
\newcommand{\SSX}{\mathbb{S}_X}
\newcommand{\SSi}{\mathbb{S}_i}
\DeclareMathOperator{\Hom}{Hom}
\DeclareMathOperator{\Ext}{Ext}
\DeclareMathOperator{\End}{End}
\DeclareMathOperator{\add}{add}
\DeclareMathOperator{\Cone}{Cone}

\begin{document}
\title{Tilting bundles on blowups along smooth centers}
\author{Parsa Bakhtary}
\address{Independent}
\email{pbakhtary@gmail.com}
\date{}
\begin{abstract}
We show that the existence of tilting bundles is preserved under
blowups when the ambient variety and the center both admit tilting
bundles. Let $Y$ be a smooth connected projective scheme over a field
and $Z$ a nonempty smooth connected closed subscheme of codimension
at least two. If $Z$ admits a tilting bundle, the pullback of any
tilting bundle on $Y$ can be completed to a tilting bundle on the
blowup. As an application, we show that a smooth complex Fano
threefold admits a tilting bundle if and only if its third Betti
number vanishes. To prove the blowup theorem, we give a necessary
and sufficient condition for completing a tilting bundle across a
semiorthogonal decomposition in terms of two bounds on derived fibers. Serre duality gives a dimension inequality
that guarantees both bounds. Applications include wonderful
compactifications of subspace arrangements, Fulton--MacPherson
compactifications and the moduli spaces $\overline M_{0,m}$ of
stable pointed rational curves.
\end{abstract}
\maketitle

\section{Introduction}

Let $k$ be a field. A rational point $p$ of $\PP^1_k$ with equation
$\ell=0$ gives the familiar sequence
\[
  0\longrightarrow\OO_{\PP^1}(-1)\xrightarrow{\ \ell\ }
  \OO_{\PP^1}\longrightarrow\OO_p\longrightarrow0.
\]
As $p$ varies, the two line bundles remain the same. It is the map
between them that tells us which point we have chosen. What is
perhaps more surprising is that these same two line bundles suffice
to describe \emph{every} coherent sheaf on $\PP^1$. In 1978
Beilinson \cite[Sections~3--4]{Bei} showed that every coherent
sheaf on $\PP^n$ can be represented by a bounded complex of
finite direct sums of $\OO(-n),\ldots,\OO(-1),\OO$. Its cohomology is the given
sheaf in degree zero and vanishes elsewhere.

The direct sum of these $n+1$ line bundles is the classical example
of a \emph{tilting bundle}. For a smooth projective $k$-scheme $Y$
write $D(Y)=D^b(\operatorname{coh}Y)$ for the bounded derived category
of coherent sheaves on $Y$. A vector bundle $T$ is tilting if it
generates $D(Y)$ and $\Ext^a_Y(T,T)=0$ for $a>0$. Generation means
that every object can be built from $T$ by shifts, cones, finite
direct sums and direct summands. Once we have such a bundle, its endomorphism
algebra determines the entire category $D(Y)$. Indeed,
$\mathbf R\Hom_Y(T,-)$ identifies $D(Y)$ with the bounded derived
category of finite-dimensional right modules over $\End_Y(T)$
\cite[Section~1.4 and Theorem~1.8]{BH}. For instance, if $K_F$ and
$K_G$ are complexes as above representing coherent sheaves $F$ and
$G$ on $\PP^n$, then $\Ext^a(F,G)$ is simply the space of chain
maps $K_F\to K_G[a]$ modulo homotopy (Section~\ref{sec:models}).

Beilinson's line bundles, in the order given above, form a
\emph{full strong exceptional collection}. Recall that a sequence
of vector bundles is \emph{exceptional} if each has endomorphism
ring $k$ and no higher self-Ext, and all Ext groups, including
Hom, vanish from a later bundle to an earlier one. The collection
is \emph{full} if it generates $D(Y)$, and \emph{strong} if the
higher Ext groups vanish in the other direction as well.
Thus the direct sum of a full strong exceptional collection of
bundles is tilting. Bondal \cite[Theorem~6.2]{Bo} proved the
equivalence above for smooth varieties with a full strong exceptional
collection. The summands of a tilting bundle need no ordering.
Even an indecomposable summand may have nonscalar endomorphisms,
as on the blowup of $\PP^3$ at a point (Section~\ref{sec:blowupformula}).

Already among curves the projective line is special. On a smooth
connected projective curve $C$ of positive genus over $\mathbb C$,
a nonzero regular differential gives a nonzero map
$T\to T\otimes\omega_C$ for any nonzero bundle $T$.
Thus $\Ext^1_C(T,T)\ne0$ by Serre duality, so $C$ has no tilting bundle.

In this paper we study the behavior of tilting bundles under
blowups. Suppose that $Y$ and a smooth center of codimension at least
two both admit tilting bundles. On the blowup, the pullback of a tilting
bundle on $Y$ still has vanishing higher self-Ext but misses the
part of the derived category contributed by the center.
We show how to complete this particular bundle to a tilting bundle.

\begin{theorem}\label{thm:main}
Let $k$ be a field, let $Y$ be a smooth connected projective
$k$-scheme and let $Z\subset Y$ be a nonempty smooth connected closed
subscheme of codimension $c\ge2$. Write
$f\colon X=\operatorname{Bl}_Z Y\to Y$ for the blowup.
If $T_Y$ is a tilting bundle on $Y$ and $Z$ admits a tilting bundle,
then $X$ has a tilting bundle containing $f^*T_Y$ as a direct summand.
\end{theorem}

More generally, a \emph{tilting object} is a generator with no maps
to its nonzero shifts. It may be a complex. Novakovi\'c asks whether
tilting objects on $Y$ and $Z$ imply the existence of one on $X$
\cite[Definition~3.2 and end of Section~3.2, p.~98]{N}.
Theorem~\ref{thm:main} answers this question when the given objects
are bundles.

Our main application concerns Fano threefolds.

\begin{theorem}\label{thm:fano}
Let $X$ be a smooth complex Fano threefold. The following conditions
are equivalent.
\begin{enumerate}
\item $X$ admits a tilting bundle.
\item $D(X)$ admits a tilting object.
\item The third Betti number $b_3(X)$ vanishes.
\item The Hodge number $h^{1,2}(X)$ vanishes.
\end{enumerate}
\end{theorem}

The necessity of $b_3(X)=0$ follows from Buchweitz and Hille
\cite[Theorem~5.1]{BH}. For the converse we follow Ciolli
\cite[Proposition~1]{Ci}, who used the Mori--Mukai classification
to construct full exceptional collections when $b_3(X)=0$.
The difficulty is that higher Ext groups between earlier and later
terms of a full exceptional collection may be nonzero.

The conditions of Theorem~\ref{thm:fano} hold in $59$ of the $105$
deformation families. The proof uses all three constructions in
Section~\ref{sec:blowup}.
We start with projective bundles and short exceptional collections
of vector bundles. Each subsequent blowup is along a rational curve.
Indeed, blowing up a smooth connected curve of genus $g$ adds $2g$
to the third Betti number, which must be zero at the end.
Thus Theorem~\ref{thm:main} applies at every step.

\subsection*{A twisted cubic}
Theorem~\ref{thm:main} imposes no compatibility between $T_Y|_Z$
and a tilting bundle on $Z$. For example, blow up $\PP^3$ along a twisted cubic
$C\simeq\PP^1$. Write $j\colon E\hookrightarrow X$ for the
exceptional divisor and $p\colon E\to C$ for its projection.
Take the standard tilting bundles
\[
 T_Y=\bigoplus_{a=0}^3\OO_{\PP^3}(a),\qquad
 G=\OO_{\PP^1}\oplus\OO_{\PP^1}(1).
\]
With the pullback component first, Orlov's blowup formula gives
the generator $f^*T_Y\oplus j_*p^*G$ of $D(X)$. A hyperplane
cuts out a divisor of degree three on $C$. Since
$\mathbf Rp_*\OO_E=\OO_C$, adjunction gives
\[
 \Ext^1_X(f^*\OO_{\PP^3}(1),j_*\OO_E)
   \simeq H^1(\PP^1,\OO_{\PP^1}(-3))\simeq k^2.
\]
Thus the sum has higher self-Ext. Theorem~\ref{thm:main} allows us
to replace the part supported on $E$ by a vector bundle while
keeping all four pullbacks. We can then blow up, for example, a
fiber of $p$ over a rational point and keep the pullback of the
entire bundle just constructed.

Over $\mathbb C$, blowing up a smooth plane cubic instead gives
a rational threefold with $b_3=2$ and hence no tilting object.

\subsection*{Consequences}
Over an algebraically closed field every smooth projective rational
surface is obtained from $\PP^2$ or a Hirzebruch surface by point
blowups \cite[p.~3]{HPS}. Each Hirzebruch surface is a projective
bundle over $\PP^1$. Thus Section~\ref{sec:projective} and
Theorem~\ref{thm:main} recover the existence theorem of Hille and
Perling \cite[Theorem~1.1]{HP}.

Theorem~\ref{thm:wonderful} treats wonderful compactifications
when the ambient variety and all nonempty intersections admit
tilting bundles. This applies to linear subspaces and to the
Fulton--MacPherson spaces of ordered points. For $\overline M_{0,m}$
we use Keel's tower directly (Corollary~\ref{cor:curves}).

For a smooth complex projective threefold the criterion $b_3=0$
still applies if it admits a birational morphism to a smooth Fano
threefold and every fiber has dimension at most one
(Corollary~\ref{cor:danilov}).
We conjecture that $b_3=0$ suffices for every smooth complex
projective rational threefold (Conjecture~\ref{conj:rational}).
This would include all smooth complex projective toric threefolds.

\subsection*{Outline of the proof}
Consider first the blowup $f\colon X\to\PP^2_k$ of a rational point
$p$. Let $E$ be the exceptional curve and $H$ the pullback of a line.
Pulling back Beilinson's bundle gives
\[
 P=\OO_X\oplus\OO_X(H)\oplus\OO_X(2H).
\]
By Orlov's blowup formula, $P\oplus\OO_E$ generates $D(X)$.
Here the sum already has no higher self-Ext, as we check in
Section~\ref{sec:sod}. It is a tilting sheaf. We still need to
replace $\OO_E$, which is supported on the exceptional curve, by
a vector bundle on $X$.

Since $f$ contracts $E$ to a point, restricting the last summand
of $P$ to $E$ gives an exact sequence
\[
 0\longrightarrow\OO_X(2H-E)\longrightarrow\OO_X(2H)
   \longrightarrow\OO_E\longrightarrow0.
\]
Adjoining the kernel to $P$ still gives a generator, since the
sequence recovers $\OO_E$. We must also ensure that the
enlarged bundle has no higher self-Ext.

In this example the map comes from the Koszul resolution of $k(p)$
on the plane. Twisting by $\OO(2)$ and pulling back to $X$ gives
a three-term complex mapping to $\OO_E$. We used only its last
term. As we will see in Section~\ref{sec:plane}, using the last
two terms also works and gives the line bundle $\OO_X(E)$.
Using all three leaves nonzero cohomology in degree one.

In general, let $P$ be the bundle constructed so far and $F$ a
sheaf generating the next component. As in the plane example,
assume that $F$ has no higher self-Ext and no maps to any shift of $P$.
The \emph{projection} of $F$ onto the subcategory generated by $P$
plays the role of the Koszul complex. We represent it by a complex
$C$ of direct summands of finite sums of $P$. It comes
with a map $C\to F$ through which every map from a shift of $P$
to $F$ factors uniquely in $D(X)$.

Following Liu, Vit\'oria and Yang \cite[Theorem~3.1]{LVY}, we
shift $C\to F$ to put $F$ in degree $s$. We retain just the terms
of the shifted $C$ in positive degrees and take the cone of the
resulting map to the shifted $F$. On the plane, $s=1$ retains
the last term and $s=2$ the last two. Adjoining the cone to $P$
gives a generator of the enlarged subcategory with no maps to its positive shifts. Such a
generator is called \emph{silting}. If it is a sheaf, maps to
negative shifts vanish as well. We need the stronger conclusion
that it is locally free, so we can use it in the next blowup.

To decide whether the cone is a vector bundle we restrict a
locally free resolution of it to each point. For a fixed $F$,
Theorem~\ref{thm:test} gives a lower and an upper bound on $s$.
Below the lower bound, some fiber has negative cohomology.
Above the upper bound, some fiber has positive cohomology.
The cone is a vector bundle precisely when both bounds hold.
The theorem also gives a converse. If any tilting bundle completing $P$
exists, one can recover a silting object of the new component
satisfying both fiber bounds.

\subsection*{Iteration and the dimension bound}
For a center $Z$ of codimension $c$, Orlov's formula gives $c-1$
copies of $D(Z)$ to add, one at a time. In each copy the tilting
bundle on $Z$ gives us a sheaf $F$ on the exceptional divisor.
Each step changes the bundle $P$ used to build the next complex.
To carry out the induction we must show that the interval of
shifts remains nonempty at every step.

The left endpoint is the least $w$ such that $F$ has a free
resolution of length at most $w$ near every point of $X$.
We need only show that the right endpoint is at least $w$.
Serre duality lets us do this by counting the components still
to come, without computing each new projection.

Let $n=\dim X$. Suppose the component we are adding comes from a
scheme of dimension $e$ and $b$ components follow it. Under the
hypotheses of Theorem~\ref{thm:count}, every integer $s$ in the range
\[
                     w\le s\le n-e-b
\]
works. Thus it suffices that $e+w+b\le n$.

On a blowup, $F$ is locally free on the exceptional divisor.
Near each point of the divisor, its equation gives a free resolution
of $F$ on $X$ of length $w=1$. As $c$ grows, the number of
components increases by exactly the amount that $e=n-c$ decreases.
Since $b\le c-2$, we have $n-e-b\ge2$. Thus $s=1$ works at every step.

\subsection*{Conventions}
Write $\bar k$ for an algebraic closure of $k$. A variety is an
integral separated scheme of finite type over $k$. Bundles are locally
free sheaves of finite rank. Pullbacks, pushforwards
and tensor products of complexes are derived. Our complexes are
cohomologically graded, so $F[t]^a=F^{a+t}$ and a sheaf $F$ placed
in degree $b$ is written $F[-b]$.

\section{Two line bundles on the blowup of the plane}\label{sec:plane}

Return to the blowup $f\colon X\to\PP^2_k$ at $p$.
Orlov's formula \cite[Theorem~4.3]{Or} puts $\OO_E(-1)$ before
the pullbacks. Moving this component to the right replaces its
generator by $\OO_E$ (Section~\ref{sec:blowupformula}). We view
sheaves on $E$ as sheaves on $X$ by extension by zero.

Choose independent linear forms $x,y$ vanishing at $p$. On the plane
the Koszul resolution of $k(p)$, twisted by $\OO(2)$, has three terms.
On $X$ its pullback is the complex
\begin{equation}\label{eq:koszul}
 C=\bigl[\,\OO_X\xrightarrow{(-y,x)^{\mathsf t}}
       \OO_X(H)^{\oplus 2}\xrightarrow{(x,y)}\OO_X(2H)\,\bigr]
       \qquad\text{in degrees }-2,-1,0.
\end{equation}
Choose a basis of $\OO(2)|_p$ to identify the last cokernel with
$\OO_E$. Locally the forms $x,y$ generate the ideal
$\mathcal I_p$ of $p$. The ideal they generate on $X$ is
$\mathcal I_p\OO_X=\OO_X(-E)$. This is the image ideal in
$\OO_X$. On the chart $y=xv$ the ideal is $(x)$,
whereas the tensor pullback of $\mathcal I_p$ has two generators
with relation $x(-v,1)$ and hence has torsion.
Thus the image of $(x,y)$ is $\OO_X(2H-E)$. Its kernel is a line
bundle, and taking determinants identifies it with
$\OO_X(2H)\otimes\OO_X(2H-E)^{-1}=\OO_X(E)$. This gives the exact sequence
\begin{equation}\label{eq:plane}
 0\longrightarrow\OO_X(E)\longrightarrow\OO_X(H)^{\oplus 2}
 \xrightarrow{(x,y)}\OO_X(2H)\longrightarrow\OO_E\longrightarrow0.
\end{equation}

Read \eqref{eq:plane} from the right. Place $\OO_E$ in degree one
and precede it by $\OO_X(2H)$ in degree zero. The resulting complex
represents $\OO_X(2H-E)$. Place $\OO_E$ in degree two instead and
use two terms of $C$ to reach degree zero. Now the complex represents
$\OO_X(E)$. Either line bundle, together with $P$, recovers $\OO_E$
by taking cones. We will prove in Section~\ref{sec:return} that both
sums with $P$ have vanishing higher self-Ext.

The following table compares these two choices with the two
extreme cases. In row $s$ we place $\OO_E$ in degree $s$, writing
it as $\OO_E[-s]$, and precede it by the last $s$ terms of $C$.
\[
\begin{array}{r|cccc|l}
 s &\text{degree }0&1&2&3&\text{object represented}\\ \hline
 0 &\OO_E& & & &\OO_E\\
 1&\OO_X(2H)&\OO_E&&&\OO_X(2H-E)\\
 2&\OO_X(H)^{\oplus2}&\OO_X(2H)&\OO_E&&\OO_X(E)\\
 3&\OO_X&\OO_X(H)^{\oplus2}&\OO_X(2H)&\OO_E&\OO_E(-1)[-1]
\end{array}
\]
The outer rows fail for different reasons. At $s=0$,
the resolution $[\,\OO_X(-E)\to\OO_X\,]$ of $\OO_E$ has a term
in degree $-1$ that survives on every fiber along $E$. At $s=3$,
the first differential maps $\OO_X$ into the kernel $\OO_X(E)$
by a section vanishing along $E$ (Section~\ref{sec:return}).
The quotient $\OO_E(E)=\OO_E(-1)$ survives in degree one.

\section{A criterion for extending a tilting bundle}\label{sec:test}

\subsection{Reading the blowup formula}\label{sec:sod}
We spell out the order in which we will use $P$ and $\OO_E$.
For objects $F,G$ write $\Hom^a(F,G)=\Hom(F,G[a])$.
For sheaves and $a\ge0$ these are the usual Ext groups.
Let $\Hom^\bullet(F,G)$ be the graded vector space with terms
$\Hom^a(F,G)$, $a\in\mathbb Z$, and $\Hom^{>0}(F,G)$ its
positive-degree part. For subcategories a Hom vanishing refers
to every pair of objects in the indicated order.

Let $\mathcal D$ be a triangulated category and $\cA,\cC$ full
triangulated subcategories. A \emph{semiorthogonal decomposition}
$\mathcal D=\langle\cA,\cC\rangle$ means that
\begin{enumerate}
\item for every $G\in\cC$, $F\in\cA$ and $a\in\mathbb Z$,
      we have $\Hom(G,F[a])=0$,
\item every $F\in\mathcal D$ fits into a triangle
      $F_{\cC}\to F\to F_{\cA}\to F_{\cC}[1]$
      with $F_{\cC}\in\cC$ and $F_{\cA}\in\cA$.
\end{enumerate}
Thus maps from right to left vanish, and the triangle assembles
the two pieces of $F$. For more components we iterate this definition.
Inside a larger category, brackets alone denote the subcategory
generated by the indicated terms. A single object in the list
stands for the subcategory it generates.

We use \emph{admissible} components. This means that the inclusion
of each component has both a left and a right adjoint. We will use
them in Section~\ref{sec:mut} to pick out the part of an object
seen by that component. All categories and functors are $k$-linear.

The formula used above now reads
\[
        D(X)=\langle f^*D(\PP^2_k),\OO_E\rangle .
\]
Here $f^*D(\PP^2_k)$ denotes the image of the fully faithful
pullback functor. It is generated by $P$. One can see the
direction of vanishing directly. For $0\le a\le2$ the resolution
of $\OO_E$ above gives the two terms
$\OO_X(aH)\to\OO_X(aH+E)$ on applying sheaf Hom into $\OO_X(aH)$.
The map is injective with cokernel $\OO_E(-1)$, which has no
cohomology. Thus $\Hom^\bullet(\OO_E,P)=0$. In the opposite
direction there are maps, for instance the quotient $\OO_X\to\OO_E$.
In fact $P|_E\simeq\OO_E^{\oplus3}$, so for $a>0$ we have
\[
 \Ext^a_X(P,\OO_E)\simeq H^a(E,\OO_E)^{\oplus3}=0.
\]
The blowup formula identifies $\OO_E$ with the image of $k$ from
the point, so it too has no higher self-Ext. Thus $P\oplus\OO_E$
is already a tilting sheaf. The row $s=0$ in the table fails
precisely because $\OO_E$ is not locally free on $X$.

\smallskip
\noindent\emph{Generation by $P$.}
We recall the diagonal argument for Beilinson's collection
on projective space (see \cite[Section~6.2]{BeS}). The direct sum of $\OO,\ldots,\OO(d)$ is tilting on $\PP^d_k$
for every $d\ge1$. Higher Ext vanishes by the cohomology of line bundles.
View $\PP^d$ as the space of lines with universal quotient $Q$.
On the product, the map from the tautological line on the first
factor to $Q$ on the second cuts out the diagonal by the $d$
differences of local coordinates. Its Koszul resolution has terms
$\OO(-a)\boxtimes\bigwedge^a Q^\vee$ for $0\le a\le d$.
Tensor with any object pulled back from the second factor and push
forward to the first. This expresses the object in the category
generated by $\OO(-d),\ldots,\OO$. Twisting the generators by
$\OO(d)$ gives the assertion.

\subsection{The subcategory to be enlarged}\label{sec:fibers}
Let $X$ be a smooth connected projective $k$-scheme. Let $\cP$
be a full triangulated subcategory of $D(X)$. We say that a vector
bundle $P$ on $X$ \emph{tilts $\cP$} if $P$ generates $\cP$ and
has no positive self-Ext. Fix such a $P$.
We allow $P=0$ for $\cP=0$.
Let $\cQ$ be the next component to be added, and $\mathcal B$ the
subcategory obtained by adjoining $\cQ$ to $\cP$. We assume that these are admissible
subcategories of $D(X)$ and that
\[
                   \mathcal B=\langle\cP,\cQ\rangle .
\]
In Section~\ref{sec:plane}, $\cP=f^*D(\PP^2_k)$,
$\cQ=\langle\OO_E\rangle$ and $\mathcal B=D(X)$. With several
components still to come, $\mathcal B$ may be smaller than $D(X)$.
We seek a vector bundle $V$ on $X$ such that $P\oplus V$ tilts
$\mathcal B$.

\subsection*{Degrees on the fibers}
For a complex $F$ of sheaves, $\mathcal H^a(F)$ denotes its
\emph{cohomology sheaf} in degree $a$, the kernel of the outgoing
differential modulo the image of the incoming one. We use
$H^a(X,F)$ for the cohomology of derived global sections.
We will also take fibers. At a closed point $x$ with residue
field $k(x)$ form the \emph{derived fiber}
\[
              F(x)=F_x\otimes^{\mathbf L}_{\OO_{X,x}}k(x).
\]
This is a complex of vector spaces. The groups $H^a(F(x))$ are
computed by taking a local free resolution, restricting it to $x$
and only then taking cohomology.
Let $\ell(F)$ and $u(F)$ be the smallest and largest integers $a$
for which $H^a(F(x))\ne0$ at some closed point. For the zero object
all lower and upper bounds are understood to hold. Our convention is
$H^a((F[-s])(x))=H^{a-s}(F(x))$, so $[-s]$ adds $s$ to both
endpoints. These are the endpoints of the Tor-amplitude of $F$.

Locally, represent $F$ by a bounded complex of finite free modules.
Over the local ring at $x$, a unit in a differential splits off a
two-term complex with identity differential, by row and column
operations. Repeat until every differential has entries in the
maximal ideal. On the fiber all the remaining differentials are zero.
Thus the nonzero terms of this minimal complex occur in exactly the
degrees visible on the fiber. The cancellations work on a neighborhood
of $x$, and open neighborhoods of all closed points cover $X$.
In particular,
\begin{equation}\label{eq:test}
 F\text{ is a vector bundle in degree zero}
 \quad\Longleftrightarrow\quad \ell(F)\ge0\ \text{ and }\ u(F)\le0 .
\end{equation}
For an integer $d$ write $F\in D^{\le d}(X)$ if
$\mathcal H^a(F)=0$ for $a>d$, and define $D^{\ge d}(X)$ similarly
using $a<d$. Then
\[
                 u(F)\le d\quad\Longleftrightarrow\quad F\in D^{\le d}(X).
\]
Indeed, in the highest nonzero degree of a minimal complex the
incoming differential lands in the maximal ideal times the last
free module. It cannot be surjective, so the cohomology sheaf
has a nonzero stalk there. This identifies the top degree on the
fiber with the top degree of the stalk cohomology.

The condition $\ell(F)\ge d$ is stronger than $F\in D^{\ge d}(X)$. Write $\operatorname{pd}$ for
projective dimension. For a nonzero sheaf $F$ the
minimal complex is a minimal free resolution, so
\[
 \ell(F)=-\max_{x\in X}\operatorname{pd}_{\OO_{X,x}}F_x .
\]
Indeed, its first term gives a nonzero Tor group on the fiber, and
the local resolutions at closed points bound the lengths everywhere.
For example, $\OO_E$ in Section~\ref{sec:plane} has endpoints $-1,0$.
At a point of $E$ the equation defining $E$ becomes zero on the fiber
of $[\,\OO_X(-E)\to\OO_X\,]$. Thus $H^{-1}((\OO_E)(x))\simeq k(x)$
there, even though $\mathcal H^{-1}(\OO_E)=0$.

\subsection{Removing a component}\label{sec:mut}
Let $i\colon\cA\hookrightarrow D(X)$ be the inclusion of an
admissible component. The right adjoint $i^!$ gives the
\emph{right projection} $\pi_{\cA}=ii^!$. Its counit
$\pi_{\cA}F\to F$ induces a bijection on maps from each object
of $\cA$ by adjunction. Dually the left adjoint $i^*$ gives
the \emph{left projection} $\lambda_{\cA}=ii^*$. Its unit
$F\to\lambda_{\cA}F$ induces a bijection on maps into each
object of $\cA$. The two projections need not agree.

For instance, on the plane blowup, $\cP=f^*D(\PP^2_k)$.
The right adjoint to pullback is pushforward, and
$f_*\OO_E=k(p)$ since $E$ is a projective line over $p$.
Thus $\pi_{\cP}\OO_E=f^*k(p)$ is the complex $C$
of \eqref{eq:koszul}. On the other hand $\lambda_{\cP}\OO_E=0$,
since $\OO_E$ has no maps to $\cP$ in any degree.

The parts left after projection are called \emph{mutations}.
Define the left mutation $L_{\cA}$ and right mutation $R_{\cA}$ by
completing the counit and unit to triangles
\begin{equation}\label{eq:mut}
\begin{aligned}
 \pi_{\cA}F&\longrightarrow F\longrightarrow L_{\cA}F
                     \longrightarrow(\pi_{\cA}F)[1],\\
 R_{\cA}F&\longrightarrow F\longrightarrow\lambda_{\cA}F
                     \longrightarrow(R_{\cA}F)[1].
\end{aligned}
\end{equation}
Applying $\Hom(A,-)$ to the first triangle and $\Hom(-,A)$ to the
second, for $A\in\cA$, gives
\[
 \Hom^\bullet(\cA,L_{\cA}F)=0,\qquad
 \Hom^\bullet(R_{\cA}F,\cA)=0.
\]
These properties characterize the triangles with the indicated
projection terms in $\cA$, by adjunction.

Both mutations are exact functors. To see this, suppose that
$\Hom^\bullet(\cA,G)=0$. The first triangle gives
$\Hom(L_{\cA}F,G)\simeq\Hom(F,G)$. Thus $L_{\cA}$ is left
adjoint to the inclusion of this orthogonal subcategory, followed
by the inclusion. Dually $R_{\cA}$ uses the right adjoint for the
objects $G$ with $\Hom^\bullet(G,\cA)=0$. Adjoints to exact
triangulated functors are exact, and these projections preserve
direct summands. Both mutations vanish on $\cA$. Inside $\mathcal B$ the objects with no maps
to $\cP$ in any degree are exactly those of $\cQ$. Thus
$R_{\cP}$ projects $\mathcal B$ onto $\cQ$ and acts there as the
identity.

Thus $R_{\cP}\OO_E=\OO_E$ in our example. For the left
mutation we take the cone of the augmentation $C\to\OO_E$.
The two line bundles in Section~\ref{sec:plane} arose by using
only part of $C$. For an object $S\in\cQ$ we apply the same
construction to $\pi_{\cP}S\to S$.

\subsection{The completion criterion}\label{sec:criterion}
An object $U$ is \emph{exceptional} if $\End(U)=k$ and
$\Hom^a(U,U)=0$ for $a\ne0$.
Call a generator $S$ of $\cQ$ with $\Hom^{>0}(S,S)=0$ a
\emph{silting object} \cite[Definition~2.1]{AI}, \cite[Section~2.3]{LVY}.
It may be a complex. For example, $\OO_E$ is exceptional since it
is the image of $k$ under the fully faithful functor from the point.
Every shift of $\OO_E$ is a silting object of $\langle\OO_E\rangle$.

Recall that we want to keep $P$ and add a vector bundle $V$.
Starting with a silting object $S$ of $\cQ$, the gluing construction
of Liu, Vit\'oria and Yang \cite[Theorem~3.1 and Remark~3.2]{LVY}
gives a silting object $P\oplus V$ of $\mathcal B$. The new
summand $V$ is a priori a complex. To decide whether it is a bundle,
we use the two triangles of the construction
\[
 S\longrightarrow V\longrightarrow B,\qquad
 A\longrightarrow V\longrightarrow L_{\cP}S,
\]
where $B$ is a complex of bundles in degrees $\ge0$ and $A$ is
one in degrees $\le0$. On each fiber the first triangle identifies
the negative cohomology of $V$ with that of $S$. The second identifies
the positive cohomology of $V$ with that of $L_{\cP}S$. For $V$ to
be a bundle, both must vanish. Conversely, these vanishings are
enough. Even if we are given a completion by some other method,
we can recover an $S$ satisfying both bounds.

\begin{theorem}\label{thm:test}
Let $X$ be a smooth connected projective $k$-scheme. Suppose
$\mathcal B=\langle\cP,\cQ\rangle$ is a semiorthogonal decomposition
with $\mathcal B,\cP,\cQ$ admissible in $D(X)$, and let $P$ be
a vector bundle on $X$ that tilts $\cP$. There is a tilting bundle
for $\mathcal B$ containing $P$ as a direct summand if and only if
$\cQ$ has a generator $S$ satisfying
\begin{equation}\label{eq:bounds}
 \Hom^{>0}(S,S)=0,\qquad
 \ell(S)\ge0,\qquad u(L_{\cP}S)\le0 .
\end{equation}
For a fixed nonzero generator $F$ of $\cQ$ with $\Hom^{>0}(F,F)=0$, the
shifts $S=F[-s]$ satisfying \eqref{eq:bounds} are exactly those with
\begin{equation}\label{eq:interval}
             -\ell(F)\ \le\ s\ \le\ -u(L_{\cP}F).
\end{equation}
\end{theorem}

The first assertion allows $S$ to vary over all silting objects
of $\cQ$. The second fixes $F$ and varies only the shift. Since
$[-s]$ adds $s$ to both fiber degrees, \eqref{eq:bounds} gives
\eqref{eq:interval}. For a sheaf $F$ the left endpoint is its
largest local projective dimension.

Sections~\ref{sec:models}--\ref{sec:construct} give the gluing
argument with the fiber calculation. Section~\ref{sec:converse}
proves necessity for any completion retaining $P$.

The correspondence between silting subcategories with a
prescribed summand and those of a quotient is due to Aihara and Iyama
\cite[Theorem~2.37]{AI}, with a generalization by Iyama and Yang
\cite[Theorem~3.7]{IY}.
In our setting the quotient $\mathcal B/\cP$ embeds in $\mathcal B$
in two ways. One image is $\cQ$, the objects with no maps to $\cP$
in any degree. The other consists of the objects receiving no maps
from $\cP$ in any degree. The two representatives $S$ and $L_{\cP}S$
agree in the quotient because the cone of $S\to L_{\cP}S$ lies in
$\cP$. The criterion tests one end of the range of fiber degrees
on each of these two representatives.

\subsection{Complexes made from \texorpdfstring{$P$}{P}}\label{sec:models}
Write $\add P$ for the summands of finite direct sums of $P$.
Every object of $\cP$ is represented by a bounded complex with terms
in $\add P$, and maps between these complexes in $D(X)$ are chain
maps up to homotopy. Indeed, from the homotopy category of bounded complexes
we have a functor
\[
 K^b(\add P)\longrightarrow D(X).
\]
It is fully faithful on single terms and their shifts, since
$\Hom^a(P,P)=0$ for $a\ne0$. Cutting off one term at a time and
applying the long exact Hom sequences proves full faithfulness for
bounded complexes in both variables.

It remains to check that the image is closed under summands.
Readers familiar with splitting idempotents in $K^b(\add P)$ can
skip this paragraph. The functor
$\Hom(P,-)$ identifies $\add P$ with the finitely generated projective
right modules over $\End(P)$, since both are obtained by splitting
idempotents on finite sums of one object. In the homotopy category an
idempotent on a bounded complex can be represented by a chain map $h$.
In each degree the underlying module has finite $k$-dimension, so for
one sufficiently large $N$ all terms split as
$\ker h^N\oplus\operatorname{im}h^N$. These splittings form a direct
sum of complexes of projectives. On the first complex $h$ is nilpotent
and on the second it is invertible. Its homotopy class is idempotent,
so it is zero on the first and the identity on the second. This splits
the given idempotent. The image is therefore the thick subcategory
generated by $P$, as claimed.

\subsection{Constructing the bundle}\label{sec:construct}
Suppose $S$ satisfies \eqref{eq:bounds} and generates $\cQ$. Choose a
bounded complex $C$ of terms in $\add P$ representing $\pi_{\cP}S$.
The counit gives a map $C\to S$ in $D(X)$. Taking its whole cone
would give $L_{\cP}S$, for which we have only an upper bound. We
take the cone of part of this map instead.

Let $C_+$ be the subcomplex that agrees with $C$ in degrees
$\ge1$ and is zero elsewhere. Put $A=C/C_+$ and $B=C_+[1]$.
We cut between terms of the chosen complex. This is called
\emph{brutal~truncation}. In particular
$A^0=C^0$ even if the differential $C^0\to C^1$ is nonzero.
In $B$, the term $C^1$ moves to degree zero.

\[
\begin{array}{c|ccccc}
 &\cdots&-1&0&1&\cdots\\ \hline
 A&\cdots&C^{-1}&C^0&0&\cdots\\
 B&\cdots&0&C^1&C^2&\cdots .
\end{array}
\]
The inclusion $C_+\hookrightarrow C$ is a chain map. We compose it
in $D(X)$ with the counit $C\to S$ and form the cone
\[
 V=\Cone\bigl(C_+\lhook\joinrel\longrightarrow C
                    \longrightarrow S\bigr).
\]
The cone of the inclusion is $A$, the cone of the composite is $V$,
and the cone of the counit is $L_{\cP}S$. The octahedral axiom
puts these three cones, in this order, in a triangle. It is the
last column of the diagram
\[
 \begin{tikzcd}[column sep=3em,row sep=1.5em]
 C_+ \arrow[r,hook]\arrow[d,"{\mathrm{id}}"'] & C\arrow[r]\arrow[d] & A\arrow[d]\\
 C_+ \arrow[r] & S\arrow[r]\arrow[d] & V\arrow[d]\\
 & L_{\cP}S\arrow[r,"{\mathrm{id}}"'] & L_{\cP}S .
 \end{tikzcd}
\]
The first two rows and the last two columns are triangles with their
connecting maps suppressed. Rotating the middle row and reading the
last column gives
\begin{equation}\label{eq:two}
 \begin{aligned}
 S&\longrightarrow V\longrightarrow B\longrightarrow S[1],\\
 A&\longrightarrow V\longrightarrow L_{\cP}S\longrightarrow A[1].
 \end{aligned}
\end{equation}

When the counit is given by a chain map, as in the plane example,
the cone simply attaches $C^1,C^2,\ldots$ to $S$, placing $C^b$
in degree $b-1$. In general the two triangles
\eqref{eq:two} suffice, without choosing a chain map from $C$ to a
fixed representative of $S$.

Take the derived fiber at any closed point. In the first triangle,
$S(x)$ has no negative cohomology by hypothesis and $B(x)$ has no
negative terms. It follows that $V(x)$ has no negative cohomology.
In the second triangle, $A(x)$ has no positive terms and
$(L_{\cP}S)(x)$ has no positive cohomology. Thus $V(x)$ has no
positive cohomology either. By \eqref{eq:test}, $V$ is a vector bundle.

As a sheaf, $P\oplus V$ has no negative self-Ext. We now prove
the positive Ext vanishings. For the maps out
of $V$ use $\Hom^\bullet(S,P)=0$ in the first triangle. For the maps
into $V$ use $\Hom^\bullet(P,L_{\cP}S)=0$ in the second. We obtain
\[
 \Hom^a(V,P)\simeq\Hom^a(B,P),\qquad
 \Hom^a(P,V)\simeq\Hom^a(P,A).
\]
The groups on the right vanish for $a>0$. Indeed, the complex computing maps
from $B$ to $P$ has a term $\Hom(B^b,P)$ in degree $-b\le0$, while
the one computing maps from $P$ to $A$ has $\Hom(P,A^b)$ in degree
$b\le0$.

For the self-Ext of $V$, observe that the maps $S\to V$ and
$S\to L_{\cP}S$ induce isomorphisms
\begin{equation}\label{eq:self}
 \Hom^\bullet(V,L_{\cP}S)
 \xrightarrow{\ \sim\ }\Hom^\bullet(S,L_{\cP}S)
 \xleftarrow{\ \sim\ }\Hom^\bullet(S,S).
\end{equation}
The first uses $\Hom^\bullet(B,L_{\cP}S)=0$ and the second uses
$\Hom^\bullet(S,C)=0$. We also need the vanishing of $\Hom^{>0}(V,A)$. Build $A$ from its terms
$A^b[-b]$ with $b\le0$ by successive cones. For $a>0$ we have
\[
 \Hom^a(V,A^b[-b])=\Hom^{a-b}(V,A^b)=0,
\]
since $a-b>0$, $A^b\in\add P$ and $\Hom^{>0}(V,P)=0$.
The outside groups in
\[
 \Hom^a(V,A)\longrightarrow\Hom^a(V,V)
             \longrightarrow\Hom^a(V,L_{\cP}S)
\]
therefore vanish for $a>0$. This proves all the required vanishings. Finally
$P$ generates the complex $B$, so the first triangle of \eqref{eq:two} recovers
$S$ from $P$ and $V$. Hence $P\oplus V$ generates $\mathcal B$.
This proves sufficiency in Theorem~\ref{thm:test}.

\subsection{The two choices on the plane}\label{sec:return}
In Section~\ref{sec:plane} take $\cP=f^*D(\PP^2)$ and $F=\OO_E$.
We compute both endpoints in \eqref{eq:interval} directly.
We saw in Sections~\ref{sec:fibers} and~\ref{sec:mut} that
$\ell(F)=-1$ and $\pi_{\cP}F=f^*k(p)=C$. The augmentation
$C\to\OO_E$ corresponds by adjunction to the identity of $k(p)$
with the chosen trivialization. Its cone is therefore $L_{\cP}F$.

The only possible nonzero cohomology of this cone is in degree $-2$, where
it is the quotient $\OO_X(E)/\OO_X$. Indeed, the first differential
in \eqref{eq:koszul} maps $\OO_X$ into the kernel $\OO_X(E)$ of
$(x,y)$. In a chart where $y=xv$ it is $x(-v,1)^{\mathsf t}$, with
$(-v,1)^{\mathsf t}$ a generator of that kernel. The other chart
gives the same vanishing along $E$. Hence
\[
 L_{\cP}F=\OO_E(E)[2]=\OO_E(-1)[2],\qquad u(L_{\cP}F)=-2.
\]
The allowed interval \eqref{eq:interval} is exactly $1\le s\le2$.

For $s=1$, the positive part of $C[-1]$ consists of $\OO_X(2H)$ in
degree one. Thus $B=\OO_X(2H)$. Rotating the first triangle of
\eqref{eq:two} to start at $V$ gives the short exact sequence
\[
 0\longrightarrow\OO_X(2H-E)\longrightarrow\OO_X(2H)
   \longrightarrow\OO_E\longrightarrow0 .
\]
On fibers along $E$, the two objects $S=\OO_E[-1]$ and
$L_{\cP}S=\OO_E(-1)[1]$ have degrees $0,1$ and $-2,-1$,
respectively. The bundle $V=\OO_X(2H-E)$ has only degree zero.

For $s=2$, the positive part of $C[-2]$ has two terms and the
quotient $A$ is $\OO_X$ in degree zero. Now $L_{\cP}S=\OO_E(E)$.
The second triangle of \eqref{eq:two} gives
\[
 0\longrightarrow\OO_X\longrightarrow\OO_X(E)
   \longrightarrow\OO_E(E)\longrightarrow0 .
\]
Since $F$ generates the exceptional component and has no higher
self-Ext by the blowup formula, Section~\ref{sec:construct} proves
that both sums with $P$ are tilting bundles.

The preceding component matters. Keep $F=\OO_E$ but take
$\cP=0$ and $\mathcal B=\cQ=\langle\OO_E\rangle$. Now
$L_{\cP}F=F$, so \eqref{eq:interval} reads $1\le s\le0$.
In this case we can also rule out every other choice of generator.
All objects of $\mathcal B$ have cohomology supported on $E$,
so $\mathcal B$ contains no nonzero vector bundle on $X$.

\subsection{Recovering the two bounds}\label{sec:converse}
This direction will play no role in the dimension estimate.
It explains why the two different objects in \eqref{eq:bounds}
are forced by the requirement that $P$ be a summand.

Suppose $P\oplus V$ is a tilting bundle for $\mathcal B$. Set
\[
 S=R_{\cP}V,\qquad B=\lambda_{\cP}V,\qquad A=\pi_{\cP}V .
\]
Applying $R_{\cP}$ to the generators $P,V$ gives $0,S$, so $S$
generates $\cQ$. We again have \eqref{eq:two}. The first triangle is
the second of \eqref{eq:mut}, and applying $L_{\cP}$ to it identifies
$L_{\cP}S$ with $L_{\cP}V$ because $B$ belongs to $\cP$. This gives
the second triangle.

We need representatives of $A$ and $B$ with the same term bounds as
before. By adjunction
\[
 \Hom^\bullet(P,A)=\Hom^\bullet(P,V),\qquad
 \Hom^\bullet(B,P)=\Hom^\bullet(V,P)
\]
are concentrated in degree zero. Choose complexes in $\add P$ for
$A$ and $B$.

Applying $\Hom(P,-)$ term by term to the first yields
a bounded complex of projective right $\End(P)$-modules with zero
positive cohomology. If its last nonzero term is in degree $b>0$,
the differential onto that term is surjective. It splits because the
target is projective. Removing this contractible pair and repeating
gives a representative in degrees $\le0$. Transfer it back to $\add P$.
For $B$ use $\Hom(-,P)$, which identifies $(\add P)^{\mathrm{op}}$
with projective left modules. The degrees reverse, so the same
argument gives $B$ in degrees $\ge0$.

Rotate \eqref{eq:two} to read
\[
 B[-1]\longrightarrow S\longrightarrow V,\qquad
 V\longrightarrow L_{\cP}S\longrightarrow A[1].
\]
On fibers $B[-1]$ starts in degree at least $1$, $A[1]$ ends in
degree at most $-1$, and $V$ is in degree zero. These are precisely
the bounds in \eqref{eq:bounds}. Finally, for $a>0$ the sequence
\[
 \Hom^a(V,V)\longrightarrow\Hom^a(V,L_{\cP}S)
                    \longrightarrow\Hom^{a+1}(V,A)
\]
has zero outside terms, the last by the term bound on $A$. The
isomorphisms \eqref{eq:self} still hold by the same orthogonalities.
They give $\Hom^{>0}(S,S)=0$. This completes the proof
of Theorem~\ref{thm:test}.\qed

\section{A dimension bound}\label{sec:count}

On the plane a single Koszul complex gave the right endpoint
of \eqref{eq:interval}. In a longer decomposition each new projection
depends on the preceding steps. We can avoid computing them all
by bounding the right endpoint from below.

Recall that a triangulated functor is \emph{$t$-exact} if it
preserves $D^{\le d}$ and $D^{\ge d}$ for every $d$. Examples
include flat pullback and pushforward by a closed immersion.

\begin{theorem}\label{thm:count}
Let $X$ be smooth connected projective of dimension $n$ over $k$.
Suppose we have a semiorthogonal decomposition with admissible components
\[
 D(X)=\langle\cP,\cQ_1,\ldots,\cQ_r\rangle
\]
and a tilting bundle $P$ for $\cP$, possibly $P=0$ for $\cP=0$.
For each $i$ let $\cQ_i$ be the image of a fully faithful,
$k$-linear, $t$-exact triangulated functor $\Phi_i\colon D(Z_i)\to D(X)$, where $Z_i$ is a
nonempty smooth projective $k$-scheme of pure dimension $e_i$ with
a tilting bundle $G_i$. Let $w_i$ be the maximum local projective
dimension on $X$ of the sheaf $F_i=\Phi_iG_i$.
If
\begin{equation}\label{eq:count}
                   e_i+w_i+(r-i)\le n\qquad(1\le i\le r),
\end{equation}
then there are tilting bundles $P_i$ for
$\langle\cP,\cQ_1,\ldots,\cQ_i\rangle$ such that $P_0=P$ and
$P_{i-1}$ is a direct summand of $P_i$ for each $i\ge1$.
\end{theorem}

The sheaf $F_i$ generates $\cQ_i$ and has no positive
self-Ext by full faithfulness. Its lower fiber degree is $-w_i$.
At the $i$th step write
\[
 D(X)=\langle\cA,\cQ_i,\cC\rangle,\qquad
 \cA=\langle\cP,\cQ_1,\ldots,\cQ_{i-1}\rangle,\quad
 \cC=\langle\cQ_{i+1},\ldots,\cQ_r\rangle .
\]
We apply Theorem~\ref{thm:test} to $\langle\cA,\cQ_i\rangle$ with
$P_{i-1}$ as the old bundle. We need $u(L_{\cA}F_i)\le-w_i$. The
bundle already constructed on the left might be complicated. Serre
duality lets us estimate this degree using the components on the right.

A Serre functor $\mathbb S$ comes with natural isomorphisms $\Hom(U,V)^*\simeq\Hom(V,\mathbb S U)$,
where $*$ denotes the $k$-linear dual. On a smooth projective
scheme of pure dimension $d$ it tensors with the canonical line
bundle and shifts by $d$, by Serre duality.

Here is the count. Recall that $u$ is the top cohomology degree.
Starting with the sheaf $F_i$, we will perform three operations.
The inverse Serre functor of $\cQ_i\simeq D(Z_i)$ raises the degree
from $0$ to $e_i$. Right mutation through $\cC$ raises it by at most
one for each of the $r-i$ later components. The Serre functor on $X$
then lowers it by $n$. Thus the upper bound will be
$e_i+(r-i)-n$, and \eqref{eq:count} says precisely that this is at
most $-w_i$. The next two lemmas explain why these operations compute
$L_{\cA}F_i$ and why each later component costs at most one degree.

For a related comparison of left and right mutations in a helix
see Bridgeland and Stern \cite[Lemma~5.2]{BrS}.

\begin{lemma}\label{lem:rotation}
Let $\SSX$ and $\SSi$ be the Serre functors of $D(X)$ and $\cQ_i$,
respectively. For $F\in\cQ_i$ there is an isomorphism
\[
              L_{\cA}F\simeq\SSX R_{\cC}\SSi^{-1}F .
\]
\end{lemma}

\begin{proof}
Put $G=\SSi^{-1}F$, $U=R_{\cC}G$ and $W=\SSX U$. The triangle
$U\to G\to\lambda_{\cC}G$ gives
$\Hom^\bullet(U,\cA)=0$ because $G$ and $\lambda_{\cC}G$ both
lie to the right of $\cA$. Also $\Hom^\bullet(U,\cC)=0$ by
definition of $R_{\cC}$. By Serre duality,
\[
            \Hom^\bullet(\cA,W)=\Hom^\bullet(\cC,W)=0.
\]
For $H\in\cQ_i$ we have natural isomorphisms
\[
\begin{aligned}
 \Hom(H,W)&\simeq\Hom(U,H)^*\\
           &\simeq\Hom(G,H)^*\\
           &\simeq\Hom(H,F).
\end{aligned}
\]
The first line uses duality on
$X$, the second uses $\Hom^\bullet(\lambda_{\cC}G,H)=0$ in the
same triangle, and the last uses duality in $\cQ_i$.

Take the morphism $F\to W$ corresponding to the identity of $F$.
By naturality it induces isomorphisms on maps from every $H\in\cQ_i$,
including shifts. Write $K$ for the cone. Then $K$ receives no maps
in any degree from $\cQ_i$, nor from $\cC$ since this holds for both
$F$ and $W$.

To see that $K\in\cA$, decompose it in a triangle
$R\to K\to A\to R[1]$ with $R\in\langle\cQ_i,\cC\rangle$ and
$A\in\cA$. By semiorthogonality,
$\Hom(R,R)\simeq\Hom(R,K)=0$, so $R=0$. Now rotate the triangle
defining $K$ to obtain
\[
             K[-1]\longrightarrow F\longrightarrow W
                    \longrightarrow K .
\]
Since $\Hom^\bullet(\cA,W)=0$, every map from an object of $\cA$
to $F$ factors uniquely through $K[-1]$. Thus $K[-1]\to F$ is the
counit of the right projection and $W\simeq L_{\cA}F$ by
\eqref{eq:mut}.
\end{proof}

For the blowup of the plane, $\cC=0$ and the Serre functor of the
point is the identity. The lemma gives
\[
 L_{\cP}\OO_E=\OO_E\otimes\omega_X[2]=\OO_E(-1)[2],
\]
since adjunction gives $\omega_X|_E=\omega_E\otimes\OO_E(-E)
=\OO_E(-1)$. This recovers the chart calculation of
Section~\ref{sec:return}. The count is $0+1+0\le2$.
The one degree to spare accounts for the two choices of shift.

\begin{lemma}\label{lem:later}
If $M\in D^{\le d}(X)$, then
$R_{\cC}M\in D^{\le d+r-i}(X)$.
\end{lemma}

\begin{proof}
First take a single $j>i$. Write $\Phi_j^*$ for the left adjoint
of $\Phi_j$. For every $N\in D^{\ge d+1}(Z_j)$,
\[
 \Hom(\Phi_j^*M,N)=\Hom(M,\Phi_jN)=0
\]
because $\Phi_jN\in D^{\ge d+1}(X)$. Thus
$\Phi_j^*M\in D^{\le d}(Z_j)$, and applying $\Phi_j$ shows that
$\lambda_{\cQ_j}M=\Phi_j\Phi_j^*M$ still has upper degree at most $d$.
In the triangle
\[
 (\lambda_{\cQ_j}M)[-1]\longrightarrow R_{\cQ_j}M
                                     \longrightarrow M
\]
the left term has upper degree at most $d+1$. This is where one
extra degree can enter.

Starting at $M_i=M$, set $M_j=R_{\cQ_j}M_{j-1}$ for $j=i+1,\ldots,r$,
in increasing order. Each step kills maps to $\cQ_j$. For $i<h<j$
it preserves the vanishing of maps to $\cQ_h$, since the cone of
$M_j\to M_{j-1}$ belongs to $\cQ_j$ and hence has no maps to $\cQ_h$.
Thus $M_r$ has no maps to $\cC$. The cone of the composite $M_r\to M$
belongs to $\cC$ by successive applications of the octahedral axiom.
This identifies $M_r$ with $R_{\cC}M$. There were $r-i$ steps.
\end{proof}

\begin{proof}[Proof of Theorem~\ref{thm:count}]
Under the equivalence $\Phi_i$ the inverse Serre functor of $\cQ_i$
is the inverse Serre functor on $Z_i$. Hence
\[
 \SSi^{-1}F_i=\Phi_i(G_i\otimes\omega_{Z_i}^{-1})[-e_i].
\]
The expression before the shift is a sheaf, so the upper degree is
$e_i$. Lemma~\ref{lem:later} increases this bound by at most $r-i$.
Finally $\SSX=(-)\otimes\omega_X[n]$ lowers it by $n$. Using
Lemma~\ref{lem:rotation} and \eqref{eq:count} gives
\[
 u(L_{\cA}F_i)\le e_i+(r-i)-n\le -w_i=\ell(F_i).
\]
In particular we can always choose the left endpoint $s=w_i$
in \eqref{eq:interval}. Starting with $P_0=P$, use
Theorem~\ref{thm:test} with $S=F_i[-w_i]$ to adjoin a bundle to
$P_{i-1}$ at each step.
\end{proof}

\begin{samepage}
In the three applications below, $b$ counts the later components.
Section~\ref{sec:blocks} also illustrates how the bound can fail
when the interval in Theorem~\ref{thm:test} is nonempty.
\[
\begin{array}{l|ccc|c}
 X\ \text{or collection on }X & e&w&\max b&\max(e+w+b)\\ \hline
 \text{Blowup in codimension }c & n-c&1&c-2&n-1\\
 \text{Projective bundle of relative dimension }r\ge1 & n-r&0&r-1&n-1\\
 n+2\ \text{blocks of exceptional bundles}&0&0&n&n
\end{array}
\]
\end{samepage}

\section{Three applications of the dimension bound}\label{sec:blowup}
\subsection{Blowups along smooth centers}\label{sec:blowupformula}

Let $n=\dim Y$. Denote the exceptional divisor by $E$ and use the
diagram
\[
 \begin{tikzcd}
 E\arrow[r,hook,"j"]\arrow[d,"p"'] & X\arrow[d,"f"]\\
 Z\arrow[r,hook] & Y .
 \end{tikzcd}
\]
Then $E$ is the bundle of lines in the normal bundle $N_{Z/Y}$ and
$\OO_E(1)=\OO_X(-E)|_E$. For $a\in\mathbb Z$ put
\[
 \Psi_a(G)=j_*(p^*G\otimes\OO_E(a)),\qquad
 \mathcal E_a=\Psi_a D(Z).
\]
The center is regularly embedded, since it and $Y$ are smooth.
The blowup is smooth, as one sees in local coordinates adapted to
the center, and projective over $k$. We use Orlov's blowup formula \cite[Theorem~4.3]{Or} in the form
of Bergh and Schn\"urer \cite[Theorem~6.9 and Corollary~6.10]{BeS}.
It gives fully faithful functors and the decomposition
\begin{equation}\label{eq:orlov}
 D(X)=\langle\mathcal E_{1-c},\ldots,\mathcal E_{-1}, f^*D(Y)\rangle .
\end{equation}
Their formula for perfect complexes applies here because all three
schemes $X,Y,Z$ are smooth. The components are admissible. Indeed
the functors have right adjoints by the usual pullback and pushforward
adjunctions and duality for the divisor, and the Serre functors then
supply left adjoints.

\begin{proof}[Proof of Theorem~\ref{thm:main}]
We first put $f^*D(Y)$ on the left so we can keep $f^*T_Y$.
In any full decomposition $\langle\mathcal U,\mathcal V\rangle$
of $D(X)$ we have
\[
 D(X)=\langle\mathcal V,\SSX^{-1}\mathcal U\rangle .
\]
Indeed $\mathcal U$ consists of the objects receiving no maps
from $\mathcal V$. By duality $\SSX^{-1}\mathcal U$ consists of all
objects having no maps to $\mathcal V$, which gives the decomposition
by admissibility. Apply this to all the divisor components of
\eqref{eq:orlov} together.

The canonical bundle is $\omega_X=f^*\omega_Y\otimes\OO_X((c-1)E)$.
For instance, with $Z$ given locally by $z_1=\cdots=z_c=0$, the
chart $z_j=z_1v_j$ for $2\le j\le c$ has Jacobian factor $z_1^{c-1}$.
On $E$ we therefore have
\[
 \omega_X^{-1}|_E=p^*(\omega_Y^{-1}|_Z)\otimes\OO_E(c-1).
\]
The first factor and the shift $[-n]$ in $\SSX^{-1}$ are absorbed
by autoequivalences of $D(Z)$. The twist changes $a$ into $a+c-1$.
This gives the required order
\begin{equation}\label{eq:rotated}
 D(X)=\langle f^*D(Y),\mathcal E_0,\ldots,\mathcal E_{c-2}\rangle .
\end{equation}

Full faithfulness shows that $f^*T_Y$ tilts the first component.
Choose a tilting bundle $G$ on $Z$. Each $\Psi_a$ is $t$-exact
because $p$ is flat, the twist is invertible and $j$ is a closed
immersion. Locally at a point of $E$, the sheaf $\Psi_a(G)$ is a
free module of positive rank over the quotient by a local equation
of $E$. Multiplication by that equation gives a free resolution of
length one on $X$. Its first Tor with the residue field is nonzero,
so $w_i=1$.

There are $r=c-1$ components after $f^*D(Y)$, all with source of
dimension $n-c$. At most $c-2$ components follow any one of them.
Consequently
\[
 e_i+w_i+(r-i)\ \le\ (n-c)+1+(c-2)=n-1.
\]
Theorem~\ref{thm:count} applies. More explicitly, at step $i$ we can
use $\Psi_{i-1}(G)[-1]$ in Section~\ref{sec:construct}. At each step
the old bundle is a summand of the new one, so the last bundle contains
$f^*T_Y$. For the plane this choice of shift gives the row $s=1$
of the table in Section~\ref{sec:plane}.
\end{proof}

\subsection*{A point in three-space}
For the blowup of a $k$-point $p$ of $\PP^3$, start with the
pullbacks of $\OO,\ldots,\OO(3)$. Write $H$ for the pullback of
a hyperplane. We have two steps. At each step, let $\cA$ denote the
subcategory generated by the preceding components.
Theorem~\ref{thm:count} gives the following choices in
\eqref{eq:interval}, where $s$ moves the sheaf to degree $s$.
\[
\begin{array}{c|ccc|c|c}
 F_i & e_i&w_i&r-i& u(L_{\cA}F_i)\ \text{at most}&
 \text{guaranteed }s\\ \hline
 \OO_E    &0&1&1&-2&1,2\\
 \OO_E(1) &0&1&0&-3&1,2,3
\end{array}
\]
We choose $s=1$ in both rows. For this choice we will obtain
a line bundle and an indecomposable bundle of rank four.
We return to the rank-four bundle in Section~\ref{sec:questions}.

As $E\simeq\PP^2$, we again have
$f_*\OO_E=k(p)$. The projection $f^*k(p)$ is represented by the
pulled back Koszul resolution twisted by $\OO_X(3H)$. After shifting,
only $\OO_X(3H)$ survives the cut. Thus the first new summand is
the kernel $M=\OO_X(3H-E)$ of $\OO_X(3H)\to\OO_E$.

\smallskip
\noindent\emph{The second summand.}
For the second row put
\[
 P=\bigoplus_{i=0}^3\OO_X(iH)\oplus M,\qquad
 L=\OO_X(3H),\qquad F=j_*\OO_E(1).
\]
Choose a trivialization of $L|_E$ and a basis $x_0,x_1,x_2$ of
$H^0(E,\OO_E(1))$. The second step gives the bundle $V$ in
\begin{equation}\label{eq:rankfour}
 0\longrightarrow V\longrightarrow
 \underbrace{L^{\oplus3}\oplus M}_{W}
 \xrightarrow{\ q\ } F\longrightarrow0 .
\end{equation}
On the three copies of $L$, restrict to $E$ and multiply by
$x_0,x_1,x_2$, respectively. On $M$ take the restriction map,
since $M|_E=\OO_E(1)$. This last map is surjective, so projection
onto the first three factors gives
\[
 0\longrightarrow L(-2E)\longrightarrow V
 \longrightarrow L^{\oplus3}\longrightarrow0 .
\]
In particular $V$ is locally free of rank four.

We want to represent $\pi_{\cA}F$ by a complex ending in $W$ in
degree zero, with the counit restricting to $q$ on $W$. Then the
cut in Section~\ref{sec:construct} for $s=1$ will retain just $q[-1]$.
Every map from $P$ to $F$ factors through $q$. Indeed, for
$0\le i\le3$, multiplication by a form of degree $3-i$ nonzero
at $p$ gives a map $\OO_X(iH)\to L$ that is an isomorphism on $E$.
Composing with the three maps from $L$ gives a basis of the maps
to $F$. For $M$ the restriction alone spans the space of maps.
Also $\Hom^{>0}(P,F)=0$ by the cohomology of $\OO_E(1)$ and $\OO_E$.

By adjunction $q$ lifts to $W\to\pi_{\cA}F$. Applying
$\Hom^\bullet(P,-)$ gives a surjection in degree zero and zero
groups on both sides in positive degrees. Thus the cone $D$ of
this lift satisfies $\Hom^a(P,D)=0$ for $a\ge0$.
Represent $D$ by a bounded complex in $\add P$ as in
Section~\ref{sec:models}. If its last nonzero
term is $D^a$ with $a\ge0$, every map $P\to D^a$ factors through
the last differential. Since $D^a\in\add P$, choose a split
surjection $P^{\oplus m}\to D^a$. Lift its components through
$D^{a-1}\to D^a$ and compose the lift with a section of the
surjection. This gives a right inverse to the differential.
Cancelling such pairs leaves $D$ in strictly negative degrees.

Rotate the triangle of the lift to get
$D[-1]\to W\to\pi_{\cA}F\to D$. By Section~\ref{sec:models}
we can represent the first arrow by a chain map. Its cone has
$D^a$ in degrees $a<0$ and $W$ in degree zero. The inclusion of
$W$ is the lift of $q$, as required. After shifting by $[-1]$,
the cut retains only $W[-1]$. The cone of $q[-1]$ is $V$, so
$P\oplus V$ is tilting.

\smallskip
\noindent\emph{Indecomposability of $V$.}
By \eqref{eq:rotated}, $\Hom^\bullet(F,W)=0$.
Applying $\Hom(-,W)$ to \eqref{eq:rankfour} therefore gives
$\End(W)\simeq\Hom(V,W)$. Every endomorphism of $V$ extends
uniquely to $W$ and acts on the quotient $F$ by a scalar $a$.
Write $s_E$ for the section cutting out $E$. We have
$\Hom(L,M)=0$ and $\Hom(M,L)=k s_E$. Since $s_E|_E=0$ and
the $x_i$ are independent, the matrices $h$ satisfying $qh=aq$
are exactly
\[
 h=\begin{pmatrix}aI_3&s_E b\\0&a\end{pmatrix},
 \qquad a\in k,\quad b\in k^3.
\]
Each such matrix preserves $V$. The matrices with $a=0$ form a
three-dimensional ideal of square zero. Thus
\[
 \End(V)\simeq k[t_1,t_2,t_3]/(t_1,t_2,t_3)^2 .
\]
This ring has no idempotents other than $0$ and $1$, so $V$ is
indecomposable. Its nonscalar endomorphisms also show that $V$
is not exceptional.

\subsection{Projective bundles}\label{sec:projective}
Projective bundles also preserve existence of tilting bundles, as
in Novakovi\'c \cite[Proposition~3.49 and proof of Theorem~3.50]{N}.
Here is the count in our setting. Let $Y$ be smooth connected
projective of dimension $d$ with tilting bundle $T$. For a projective
bundle $\pi\colon\PP(\mathcal U)\to Y$ of lines in a vector bundle
$\mathcal U$ of rank $r+1$, with $r\ge1$, the
projective bundle formula of Orlov \cite[Theorem~2.6]{Or}, in the
form of \cite[Theorem~6.7 and Corollary~6.8]{BeS}, gives the components $\pi^*D(Y)\otimes\OO(i)$ for $0\le i\le r$.
Here $\OO(1)$ is the relative hyperplane bundle. Retain $\pi^*T$ in
the first component. The other functors are $t$-exact and send $T$
to bundles. In \eqref{eq:count} the largest left side is therefore
$d+0+(r-1)<\dim\PP(\mathcal U)$. We can iterate, for instance to obtain
complete flag bundles by choosing one line at a time in the successive
quotients.

\subsection{Exceptional collections in blocks}\label{sec:blocks}
An exceptional collection is a sequence of exceptional objects
with no maps in any degree from a later to an earlier object.
It is full if it generates $D(X)$. A \emph{block} consists of
consecutive terms with no maps in any degree between distinct
terms in either direction.

\begin{corollary}\label{cor:blocks}
Let $X$ be smooth connected projective of dimension $n$ over $k$.
If $D(X)$ has a full exceptional collection of vector bundles
partitioned into at most $n+2$ blocks, then $X$ has a tilting bundle.
\end{corollary}

\begin{proof}
A block $U_1,\ldots,U_s$ generates a copy of the derived category of
a disjoint union of $s$ rational points. In fact the functor
\[
       (W_1,\ldots,W_s)\longmapsto
       \bigoplus_{b=1}^s W_b\otimes_k U_b
\]
is fully faithful by exceptionality and orthogonality, and $t$-exact
because each $U_b$ is a bundle. The right adjoint takes the complexes
of maps from the $U_b$, and the left adjoint takes the duals of the
complexes of maps to them. Thus the blocks give admissible components.
Take the sum of the first block as $P$. For each subsequent block
the sum corresponds to the structure sheaf of the union of points,
so $e_i=w_i=0$. After the first block at most $n+1$ blocks remain.
Each of these has at most $n$ successors, as required by
\eqref{eq:count}.
\end{proof}

Over $\mathbb C$, with $n+1$ blocks, Bridgeland and Stern
\cite[Theorem~4.5 and Corollary~4.6]{BrS} prove the stronger statement
that a full collection of sheaves in these blocks is strong, meaning
that all higher Ext groups between its terms vanish. For bundles the
original sum is then tilting. With one extra block the corollary
produces a possibly different bundle.

Hille and Perling \cite[Theorem~1.5]{HP} use universal extensions
when $\Ext^q$ between terms vanishes for $q\ge2$, with no block
count. Our bound imposes no such forward vanishing.

For at most $n+2$ terms we can use singleton blocks. We use this
observation for Fano threefolds of Picard number one in
Section~\ref{sec:primitive}. For line bundles
the block condition on distinct terms $L,M$ reads
\[
 H^q(X,L^\vee\otimes M)=H^q(X,M^\vee\otimes L)=0\quad(q\ge0),
\]
by the usual formula for Ext. For example, on $(\PP^1)^n$ group the $2^n$ exterior products of
$\OO$ and $\OO(1)$ by the number of $\OO(1)$ factors, in increasing
order. This gives $n+1$ blocks. A factor $\OO(-1)$ kills cohomology
from a later group to an earlier one, and in both directions between
distinct terms of one group. Each term is exceptional and fullness
follows by iterating the projective bundle formula.

On $(\PP^1)^3$ keep this order but leave the eight bundles in
singleton blocks. At the second term $e=w=0$ and six terms follow,
so \eqref{eq:count} would require $6\le3$. Yet the sum is tilting
by K\"unneth, since all differences of multidegrees have entries
in $\{-1,0,1\}$. Indeed, take $P=\OO$ and $F=\OO(1,0,0)$ as
the first two terms. The projection map $\OO^{\oplus2}\to F$
evaluates the two sections. Its cone is in degrees $-1,0$, so
$s=0$ belongs to \eqref{eq:interval}. Grouping the terms into four
blocks makes the count apply too.

\smallskip
\noindent\emph{An example requiring four blocks.}
On $X=\PP^1\times\PP^1$ write $\OO(a,b)=\OO(a)\boxtimes\OO(b)$
and consider
\[
 \OO,\qquad \OO(1,0),\qquad \OO(-1,1),\qquad \OO(0,1).
\]
The first projection gives two copies of $D(\PP^1)$ with twists
$0,1$ on the second factor. The pairs $\OO,\OO(1)$ and
$\OO(-1),\OO$ on the first factor give full exceptional collections
in the respective copies, by Section~\ref{sec:sod} and twisting.
Between the middle two terms we have
\[
 \Ext^1_X(\OO(1,0),\OO(-1,1))=H^1(X,\OO(-2,1))\simeq k^2
\]
by K\"unneth. Within each pair there are nonzero forward maps.
Hence no two neighbors can share a block. This collection needs
all four blocks allowed by Corollary~\ref{cor:blocks}, and its own
direct sum fails the tilting condition. Hille and Perling's
criterion also applies here, since every forward difference has
second degree $0$ or $1$, so all $\Ext^2$ vanish.

\section{Iterated blowups}\label{sec:apps}
\subsection{Examples of smooth centers}\label{sec:centers}
Starting from $\PP^3$ we may blow up any finite succession of
rational points and curves isomorphic to $\PP^1$ on the varieties
reached along the way. There is no condition on the normal bundle.

Over $\mathbb C$ the blowup along the twisted cubic in the
introduction is also a projective bundle over $\PP^2$
\cite[Section~6.1, (6.1)]{LYY}, so Section~\ref{sec:projective}
already gives a tilting bundle. To see how far we can vary the
curve, fix a smooth quadric $\PP^1\times\PP^1\subset\PP^3$ and take
\[
 C_d=\{(\varphi(t),t):t\in\PP^1\},\qquad
 Y_d=\operatorname{Bl}_{C_d}\PP^3,
\]
where $\varphi\colon\PP^1\to\PP^1$ has degree $d-1$, with $d\ge3$.
The graph $C_d$ has bidegree $(1,d-1)$. Gould and Liu study the
cones of effective cycles of these threefolds
\cite[Section~4.2]{GL}. The second projection identifies $C_d$
with $\PP^1$, so Theorem~\ref{thm:main} gives a tilting bundle on
every $Y_d$.

For $d\ge6$ even the anticanonical divisor fails to be nef.
Over $\mathbb C$ a general fiber $L$ of the first projection meets $C_d$
transversely on the quadric in $d-1$ points. The strict transform
$\widetilde L$ therefore meets the exceptional divisor in degree
$d-1$. By the canonical bundle formula of
Section~\ref{sec:blowupformula},
\[
 (-K_{Y_d})\cdot\widetilde L=4-(d-1)=5-d.
\]

Products supply further examples in every dimension. Given tilting
bundles $T,T'$ on smooth projective schemes $Y,Y'$ over $k$, the
exterior product $T\boxtimes T'$ is tilting on $Y\times_k Y'$.
Indeed its self-Ext in positive degree $q$ vanishes by K\"unneth,
since each summand $\Ext^a_Y(T,T)\otimes_k\Ext^b_{Y'}(T',T')$
with $a+b=q$ vanishes.

For generation we use Bondal and Van den Bergh
\cite[Theorems~2.1.2 and~3.1.1, Lemma~3.4.1]{BV}.
On our smooth schemes the bounded coherent category consists of
the perfect complexes. A perfect complex generates these precisely
when its shifts detect every nonzero object of the unbounded
derived category of quasi-coherent sheaves. Such a complex is
called a compact generator, and the exterior product of two compact
generators is a compact generator.

\begin{remark}\label{rem:towers}
Starting with projective spaces, we can form products, take projective
bundles and blow up along smooth connected centers of codimension at
least two that we have already obtained by these operations. Every
variety so constructed has a tilting bundle. For example, we may
blow up $\PP^5$ along the Segre image of $\PP^1\times\PP^2$,
or $\PP^d$ along a rational normal curve for any $d\ge3$.
Along a tower of blowups we can retain the pullback of the
initial tilting bundle by Theorem~\ref{thm:main}.
\end{remark}

\subsection{Wonderful compactifications}\label{sec:modelsgeom}
For a finite collection of lines in $\PP^3$ we can first blow up
their intersection points and then the transformed lines.
The latter are still copies of $\PP^1$, since blowing up a smooth
curve at a point leaves it unchanged. More generally, to apply
Theorem~\ref{thm:main} repeatedly we need
tilting bundles on the centers as they appear after the preceding
blowups. We can arrange this by keeping track of all intersections,
even those we never blow up.

We recall Li's terminology \cite[Definitions~2.1--2.2]{Li},
which extends the construction of De Concini and Procesi \cite{DP}
for subspace arrangements. Let $Y$ be a smooth geometrically
irreducible projective variety over $k$. Fix a finite nonempty
collection $\mathcal G$ of smooth geometrically irreducible proper
closed subvarieties of $Y$ defined over $k$. Write $\mathcal S$
for the nonempty scheme-theoretic intersections of one or more
members of $\mathcal G$.

We say that $\mathcal G$ is a \emph{building set} if the following
conditions hold over $\bar k$. The members of $\mathcal S$ are smooth
and irreducible and meet cleanly. This means that at any common
point the tangent space of the intersection is the intersection of
the tangent spaces. For each $S\in\mathcal S$, the minimal members
of $\mathcal G$ containing $S$ meet transversely with intersection
$S$. We call $\mathcal S$ the \emph{induced arrangement}.

The complement $U=Y\setminus\bigcup_{G\in\mathcal G}G$ embeds
diagonally in the product of the blowups $\operatorname{Bl}_G Y$.
The \emph{wonderful compactification} $Y_{\mathcal G}$ is its
closure in this product \cite[Definition~1.1]{Li}.

\begin{theorem}\label{thm:wonderful}
Let $Y$ be a smooth geometrically irreducible projective variety
over a field $k$ and $\mathcal G$ a building set on $Y$ in the
sense above. Suppose that $Y$ and every nonempty intersection of
members of $\mathcal G$ admit tilting bundles over $k$. Then the
wonderful compactification $Y_{\mathcal G}$ admits a tilting bundle
over $k$.

More precisely, blow up the successive strict transforms in any
order that places $G$ before $G'$ whenever $G\subsetneq G'$.
Every intermediate variety and every member of its induced
arrangement admit tilting bundles over $k$.
\end{theorem}

\begin{proof}
We prove the assertion about the intermediate varieties by induction.
At a given stage write $W$ for the ambient variety and $Z$ for
the next center. Over $\bar k$, Li shows that $Z$ is minimal in
the current building set \cite[Definition~2.12 and the following
remark]{Li}. In particular $Z$ belongs to the current arrangement,
so it already has a tilting bundle. Theorem~\ref{thm:main} gives
one on $\widetilde W=\operatorname{Bl}_Z W$ if the codimension is
at least two. Blowing up a Cartier divisor is an isomorphism.

Write $E$ for the inverse image of $Z$. In the building set we
replace $Z$ by $E$ and take strict transforms of the other members.
By \cite[Definition~2.7 and Proposition~2.8]{Li}, the following
list accounts for every member of the new arrangement. Let $S$
run through the old arrangement.
\begin{enumerate}
\item If $S\subseteq Z$, take its inverse image, the projective
bundle $\PP(N_{Z/W}|_S)$ over $S$.
\item If $S\not\subseteq Z$, take its strict transform
$\widetilde S=\operatorname{Bl}_{S\cap Z}S$. This is just $S$
when $S$ and $Z$ are disjoint.
\item In the second case, if $S\cap Z$ is nonempty, also take
$\widetilde S\cap E$. This is the exceptional divisor of the blowup
of $S$, hence a projective bundle over $S\cap Z$.
\end{enumerate}
To identify the strict transform, let $\mathcal I_Z$
be the ideal of $Z$.
The surjection of graded algebras
\[
 \bigoplus_{a\ge0}\mathcal I_Z^a\otimes\OO_S
       \longrightarrow \bigoplus_{a\ge0}(\mathcal I_Z\OO_S)^a
\]
with ordinary tensor products gives a closed immersion on taking
relative $\operatorname{Proj}$. Its image is the strict transform
because $S\setminus Z$ is dense in the blowup of $S$.

These constructions are defined over $k$ and commute with
extension to $\bar k$. Thus we can check the list, smoothness
and geometric irreducibility there. Each nonempty $S\cap Z$ is
itself in the old arrangement. Theorem~\ref{thm:main} and
Section~\ref{sec:projective} therefore give tilting bundles over
$k$ on all the varieties in the list. This proves the induction.

Finally, let $W'$ be the last blowup. Over $\bar k$, Li identifies
it with $Y_{\mathcal G}$ \cite[Proposition~2.13]{Li}. We explain
why this identification holds over $k$.

The closure of $U$ commutes
with extension to $\bar k$. On each affine open of the product
its ideal is the kernel of restriction to a finite affine cover
of the part of $U$ in that open, and flat base change preserves
this kernel. Li's isomorphism shows that each image ideal
$\mathcal I_G\OO_{W'}$ is invertible over $\bar k$ by the maps to the individual
blowups and the density of $U$. Invertibility descends to $k$.
The universal property gives a map over $k$ to the product, factoring
through $Y_{\mathcal G}$ by density. It becomes Li's isomorphism
over $\bar k$ since the maps agree on $U$. Faithful flatness
gives the isomorphism over $k$.
\end{proof}

\begin{corollary}\label{cor:linear}
Let $\mathcal G$ be a building set of linear subspaces of $\PP^N_k$
defined over $k$. The wonderful compactification and every
intermediate blowup in Theorem~\ref{thm:wonderful} admit tilting bundles.
\end{corollary}

\begin{proof}
Every nonempty intersection is a projective space over $k$.
Use $\OO$ on a point and the bundles of Section~\ref{sec:sod}
in positive dimension.
\end{proof}

For example, start with any finite nonempty collection of proper
linear subspaces defined over $k$ and add all nonempty intersections.
Linear spaces meet cleanly, and now each intersection is itself
the unique minimal member containing it. This gives a building set.
We may blow up in increasing order of dimension.

\begin{corollary}\label{cor:models}
Let $X$ be a smooth geometrically integral projective variety
of positive dimension over $k$ with a tilting bundle. For $m\ge2$
the Fulton--MacPherson compactification $X[m]$ of the space of
distinct ordered points of $X$ admits a tilting bundle over $k$.
So does every intermediate blowup of $X^m$ along the successive
strict transforms of the diagonals in increasing order of dimension.
\end{corollary}

\begin{proof}
For $I\subseteq\{1,\ldots,m\}$ with $|I|\ge2$, let $\Delta_I$
be the locus where all coordinates indexed by $I$ agree.
The wonderful compactification for these diagonals is the
Fulton--MacPherson space \cite{FM}, in the closure description of
\cite[Section~4.2]{Li}.

Intersections group together the coordinates that must agree.
For instance, $\Delta_{\{1,2\}}\cap\Delta_{\{3,4\}}$ in $X^4$
consists of points $(x,x,y,y)$. This copy of $X^2$ is absent
from the list of centers. In general each intersection is a
product $X^b$, one factor for each group, including singletons.
The same equalities on tangent vectors show that these intersections
are clean. The minimal diagonals containing such an intersection
correspond to its nonsingleton groups. They meet transversely
because they use disjoint sets of coordinates. Thus the diagonals
form a building set, as in \cite[Proposition~4.1]{Li}.
All powers $X^b$ admit tilting bundles by Section~\ref{sec:centers}.
Theorem~\ref{thm:wonderful} applies.
\end{proof}

Given a tilting bundle $T$ on $X$, we can start with the exterior
product $T^{\boxtimes m}$ on $X^m$ and retain its pullback as a
direct summand at every step by Theorem~\ref{thm:main}. We know of
no earlier construction of tilting bundles on $X[m]$ in the
generality of Corollary~\ref{cor:models}.

For example, $(\PP^2_{\mathbb C})[11]$ admits a tilting bundle
and is not a Mori dream space. More generally, both properties hold
for $(\PP^d_{\mathbb C})[m]$ whenever $d\ge1$ and $m\ge d+9$.
Gallardo, Gonz\'alez and Routis \cite[Theorem~1.1]{GGR} prove
that these spaces are not Mori dream spaces.

\subsection{Pointed stable rational curves}\label{sec:curves}
Write $X_m=\overline M_{0,m}$ for the moduli space of stable rational
curves with $m$ ordered markings.

\begin{corollary}\label{cor:curves}
For every field $k$ and every $m\ge3$, the space $X_m$ over $k$
admits a tilting bundle.
\end{corollary}

Manin and Smirnov \cite[Sections~2.4 and~3.1--3.2]{MS} use
Keel's tower and Orlov's formula to describe $D(X_m)$ inductively.
Over $\mathbb C$, Castravet and Tevelev \cite[Theorem~1.1]{CTtwo} give
a full exceptional collection on $X_m$ equivariant for the symmetric group.
Gallardo, Gonz\'alez Anaya, Gonz\'alez and Routis
\cite[p.~32, before Corollary~5.4]{GGGR} also assert the existence
of a full strong exceptional collection on $X_m$. The result they
cite, Castravet and Tevelev \cite[Theorem~3.4]{CTone}, gives a
semiorthogonal decomposition. We do not see how to deduce strongness
from that theorem. Here we construct a tilting bundle over any field
directly from Keel's tower, without any assertion of equivariance.

\begin{proof}
For $m\ge4$, Keel constructs $X_{m+1}$ by blowing up $X_m\times\PP^1$
in stages. At each stage the centers are disjoint smooth subvarieties
of codimension two, each a product $X_b\times X_d$ with
$3\le b,d\le m-1$. Begin with $\OO$ on $X_3=\operatorname{Spec}k$
and $\OO\oplus\OO(1)$ on $X_4=\PP^1$. Given tilting bundles through
$X_m$, Section~\ref{sec:centers} supplies them on $X_m\times\PP^1$
and every center. Disjoint centers can be blown up one at a time, as we see
on the opens omitting all but one center. Apply Theorem~\ref{thm:main}
at each step. It remains to describe the centers and explain why
the construction works over $k$.

\smallskip
\noindent\emph{The tower over $k$.} In Keel's construction
\cite[pp.~551--556, Fact~2 and Theorem~1, and p.~560, Theorem~2]{Ke}
we start with
\[
 B_1=X_m\times X_4=X_m\times\PP^1.
\]
The map $X_{m+1}\to B_1$ forgets the last mark in the first factor
and keeps the marks $1,2,3,m+1$ in the second, stabilizing in each
case. For a partition $I\sqcup I^c=\{1,\ldots,m\}$ with both parts
of size at least two, choose the part $I$ containing at most one of
$1,2,3$. The boundary divisor $D_I$ corresponding to this partition
is
\[
 D_I\simeq X_{|I|+1}\times X_{|I^c|+1}.
\]
The extra marking on each factor records the point of attachment.

At stage $a$, compose the $i$th section of the universal curve
$X_{m+1}\to X_m$ with $X_{m+1}\to B_a$ and call the result
$\sigma_a^i$. For $a=1,\ldots,m-3$, blow up $B_a$ along the union
of the images
\[
             \sigma_a^i(D_I),\qquad |I^c|=a+1,\quad i\in I,
\]
to obtain $B_{a+1}$. Keel proves that the image is independent of
$i\in I$, that the centers at a given stage are disjoint and each
is isomorphic to $D_I$, and that $X_{m+1}\to B_a$ lifts to the next
blowup. These centers have codimension two, since $D_I$ is a divisor
on $X_m$ and $B_a$ has dimension $\dim X_m+1$. The final map
$X_{m+1}\to B_{m-2}$ is an isomorphism.

\smallskip
\noindent\emph{Descent of the tower.}
Keel works over an algebraically closed field of arbitrary
characteristic \cite[p.~545]{Ke}. To use the construction over $k$,
start with the forgetful maps, sections and gluing maps, which are
defined over $\mathbb Z$ by Knudsen's construction
\cite[Proposition~2.1, Corollary~2.6, Theorem~2.7, Definition~3.6 and Theorem~3.7]{Kn}. In particular we can map the displayed product
for $D_I$ into $X_m$ over $k$. It is a closed immersion because it
is one over $\bar k$. Inductively, given $X_{m+1}\to B_a$ over $k$,
the sections and hence the proposed centers are defined over $k$.
Equality of the images, disjointness and smoothness can be checked
after the faithfully flat extension to $\bar k$. Blowups commute with
this flat base change. If $\mathcal I$ is the ideal of the union of the centers in $B_a$,
the image ideal $\mathcal I\OO_{X_{m+1}}$ is invertible over $\bar k$ by
Keel's description of the inverse image in Theorem~1(5).
Invertibility descends, so the universal property gives the lift
over $k$. Finally the last map is an isomorphism since it is one
after the same base change.

Products and smooth blowups preserve geometric integrality here,
so the connectedness hypotheses hold. Both $|I|+1$ and $|I^c|+1$
lie between $3$ and $m-1$. This justifies the induction over $k$.
Only the geometry of the tower was checked over $\bar k$. All the
bundles are constructed over $k$.
\end{proof}

\section{Threefolds over the complex numbers}\label{sec:fano}

We now prove Theorem~\ref{thm:fano}. Write $H^i(X)$ for singular
cohomology with rational coefficients and put
$b_3(X)=\dim H^3(X)$ and
$h^{p,q}(X)=\dim_{\mathbb C} H^q(X,\Omega_X^p)$.

\subsection{The contribution of the center}
By Buchweitz and Hille \cite[Theorem~5.1]{BH}, a smooth complex
projective variety admitting a tilting object has $h^{p,q}=0$
whenever $p\ne q$. In particular its third Betti number vanishes.

Let $f\colon X\to Y$ be the blowup of a smooth projective
threefold along a smooth connected curve $C$ of genus $g(C)$.
The blowup formula gives
\begin{equation}\label{eq:genus}
 b_3(X)=b_3(Y)+2g(C).
\end{equation}
Indeed, let $p\colon E\to C$ be the exceptional divisor.
Pullback gives a map of exact sequences
\[
\begin{tikzcd}[column sep=large]
 H^3(Y,C)\arrow[r]\arrow[d,"\sim"'] & H^3(Y)\arrow[r]\arrow[d,"f^*"] &
 H^3(C)\arrow[r]\arrow[d] & H^4(Y,C)\arrow[r]\arrow[d,"\sim"'] & H^4(Y)\arrow[d,"f^*"]\\
 H^3(X,E)\arrow[r] & H^3(X)\arrow[r] & H^3(E)\arrow[r] & H^4(X,E)\arrow[r] & H^4(X).
\end{tikzcd}
\]
The relative groups agree since collapsing $E$ to a point in $X$
gives the same space as collapsing $C$ to a point in $Y$.
Both maps labelled $f^*$ are injective by Poincar\'e duality since
$f$ has degree one.
As $H^3(C)=0$, the top left arrow is surjective and the top right
arrow is injective. Hence the bottom right arrow is also injective,
and the image of the bottom left arrow is $f^*H^3(Y)$. We obtain
\[
 0\longrightarrow H^3(Y)\xrightarrow{f^*}H^3(X)
 \longrightarrow H^3(E)\longrightarrow 0.
\]
The projective bundle formula
identifies $H^3(E)$ with $H^1(C)$. For a point blowup the same
argument gives no change in $b_3$.

For instance, the twisted cubic of the introduction and a smooth
plane cubic both have degree three. Blowing up $\PP^3$ along the
first gives a threefold with a tilting bundle. Blowing up along the
second gives a smooth rational threefold with $b_3=2$, so it admits
no tilting object.

\subsection{Fano threefolds}\label{sec:primitive}
We follow Ciolli's induction \cite[proof of Proposition~1 in
Section~5]{Ci}. The four line bundles on $\PP^1\times\PP^1$ in
Section~\ref{sec:blocks} illustrate why taking the direct sum of
a full exceptional collection need not give a tilting bundle. We use Theorem~\ref{thm:main}
to construct a tilting bundle at each blowup.
In the toric Fano case Uehara
\cite[Theorem~1.1]{Uh} obtained the stronger conclusion that there
is a full strong exceptional collection of line bundles.

\begin{proof}[Proof of Theorem~\ref{thm:fano}]
A tilting bundle is a tilting object, and we have seen that a
tilting object forces $b_3=0$. Since $-K_X$ is ample,
$h^{3,0}(X)=0$, so $b_3(X)=2h^{1,2}(X)$.

Suppose now that $b_3(X)=0$. We induct on the Picard number
$\rho(X)$. Following Mori and Mukai \cite[Definition~1.3]{MM},
call $X$ \emph{imprimitive} if it is the blowup of another smooth
Fano threefold $Y$ along a smooth irreducible curve $C$.
In this case \eqref{eq:genus} implies both $b_3(Y)=0$ and
$C\simeq\PP^1$. Since $\rho(Y)=\rho(X)-1$, induction gives
a tilting bundle on $Y$, and Theorem~\ref{thm:main} gives one on $X$.

It remains to treat the \emph{primitive} threefolds. By
\cite[Theorem~1.6]{MM} their Picard number is at most three.

\smallskip
\noindent\emph{Picard number one.}
By Nordskova and Van den Bergh \cite[Lemma~3.5, (3) and (4)]{NV}
the only possibilities are $\PP^3$, the smooth quadric $Q^3$, the
quintic del Pezzo threefold $V_5$ and the Fano threefolds $V_{22}$
of genus twelve. Each admits a full exceptional collection of four
vector bundles by the results of Beilinson, Kapranov, Orlov and
Kuznetsov, respectively, as recalled in the proof that (4)
implies (1) in the same lemma.
Take each bundle as a separate block and
apply Corollary~\ref{cor:blocks}.

\smallskip
\noindent\emph{Picard number two.}
In the list of nine primitive types \cite[Theorem~1.7]{MM},
the first four have $h^{1,2}=20,9,9,2$, respectively
\cite[Table~7]{Pr}. The remaining five are all $\PP^1$-bundles over $\PP^2$. Three are the projectivizations of
$\OO\oplus\OO(i)$ for $i=0,1,2$. The other two are smooth
divisors of bidegree $(1,j)$ in $\PP^2\times\PP^2$ for $j=1,2$.

To see the bundle structure in the last two cases, write the
equation as $\sum_{i=0}^2 x_i q_i(y)=0$. If all $q_i$ vanish at
$y$, their three differentials in a local trivialization are
linearly dependent. Choosing $x$ to give such a dependence makes
$(x,y)$ singular. Thus the $q_i$ define a surjection
$\OO^{\oplus3}\to\OO(j)$ on the second plane and $X$ is the
bundle of lines in its kernel. Section~\ref{sec:projective}
applies in all five cases.

\smallskip
\noindent\emph{Picard number three.}
Mori and Mukai give four possibilities
\cite[p.~104, cases (a)--(d) following Theorem~1.6]{MM}.
The first two, of anticanonical volumes $12$ and $14$, have
$h^{1,2}=8$ and $3$, respectively
\cite[Table~1, rows 3--1 and 3--2]{DBFT}. The remaining two
are $(\PP^1)^3$ and the projectivization of $\OO\oplus\OO(1,1)$
on $\PP^1\times\PP^1$.
Again Section~\ref{sec:projective} gives the required tilting bundles.
\end{proof}

Hodge numbers are constant in smooth projective families over a
connected base. Counting the rows with $h^{1,2}=h^{2,1}=0$ in
\cite[Table~1]{DBFT} gives $59$ of the $105$ deformation families. For Picard numbers
$1$ through $5$ the counts are $4,14,22,11,3$, respectively.
There is one such family for each Picard number from $6$ to $10$.

\subsection{Birational morphisms with fibers of dimension at most one}
The genus calculation also gives a criterion for certain
threefolds which need not be Fano.

\begin{corollary}\label{cor:danilov}
Let $f\colon X\to Y$ be a birational morphism of smooth complex
projective threefolds with all fibers of dimension at most one.
Suppose that $Y$ is Fano or admits a tilting bundle.
Then $X$ admits a tilting bundle if and only if $b_3(X)=0$.
In that case the bundle can be chosen to contain the pullback of
any prescribed tilting bundle on $Y$.
\end{corollary}

\begin{proof}
Only sufficiency remains. The morphism $f$ is projective.
By Danilov's theorem \cite[Theorem~1]{Da}, also recalled in
\cite[Theorem~2.3]{BB}, it factors into blowups along smooth
centers of codimension two. Blowing up the connected components
separately, write $C_1,\ldots,C_t$ for the successive curves.
By \eqref{eq:genus},
\[
 0=b_3(X)=b_3(Y)+2\sum_{i=1}^t g(C_i).
\]
Thus each $C_i$ is rational and $b_3(Y)=0$. If $Y$ is Fano,
Theorem~\ref{thm:fano} supplies a tilting bundle on $Y$.
Starting with any such bundle, apply Theorem~\ref{thm:main}
at each step, retaining the pullback each time.
\end{proof}

\section{Two questions and a conjecture}\label{sec:questions}

Let $X$ be the blowup of a smooth connected projective $k$-scheme
$Y$ along a nonempty smooth connected center $Z$ of codimension
at least two. We return first to the question of Novakovi\'c
\cite[p.~98]{N}.

\begin{question}
If $D(Y)$ and $D(Z)$ admit tilting objects, must $D(X)$ admit
a tilting object?
\end{question}

In Section~\ref{sec:blowupformula} a bundle on $Z$ gives a sheaf
on the exceptional divisor with a local resolution of length one
on $X$. This is why $w_i=1$ in the dimension bound. For a complex
on $Z$ the cohomology of a derived fiber on $X$ can occupy a longer
interval. A shift translates this interval without shortening it.

Even if we seek only a complex on $X$, a second difficulty remains.
Gluing gives a silting object, so it rules out maps to positive
shifts. In Section~\ref{sec:construct} we rule out maps to negative
shifts because the resulting object is a sheaf. For a complex
these vanishings would need a separate argument.

\begin{question}
Suppose $k=\mathbb C$ and both $Y$ and $Z$ admit full strong
exceptional collections of vector bundles. Must $X$ admit such
a collection?
\end{question}

The direct sums of the given collections are tilting bundles,
so Theorem~\ref{thm:main} applies. The resulting bundle, however,
may have indecomposable summands which are not exceptional. On the
blowup of $\PP^3$ at a point, the rank-four summand $V$ of
Section~\ref{sec:blowupformula} is indecomposable and has nonscalar
endomorphisms.

Nevertheless this blowup admits a full strong collection over
$\mathbb C$. Projection from the point gives
$\pi\colon X=\PP_{\PP^2}(\OO\oplus\OO(-1))\to\PP^2$
\cite[(4.1)]{LYY}. Pull back the collection
$\OO,\OO(1),\OO(2)$ and follow it by a second copy tensored with
the relative hyperplane bundle $\OO_\pi(1)$. The projective bundle
formula of Section~\ref{sec:projective} gives fullness and
semiorthogonality. Moreover,
$\mathbf R\pi_*\OO_\pi(1)=\OO\oplus\OO(1)$, so higher Ext
groups from the first triple to the second reduce to higher
cohomology of $\OO_{\PP^2}(a)$ with $a\ge-2$, which vanishes.

\subsection*{Rational threefolds}
Lin, Zhang and Zhang \cite[Lemma~A.1]{LZZ} show that every
smooth complex Fano threefold with $b_3=0$ is rational.
Corollary~\ref{cor:danilov} goes beyond the Fano case because
Danilov's theorem supplies a sequence of smooth blowups. Rationality alone gives a birational map to
$\PP^3$. Even if we write such a map as a sequence of blowups and
blowdowns, Theorem~\ref{thm:main} constructs a tilting bundle only in
the direction of a blowup. We propose the following extension.

\begin{conjecture}\label{conj:rational}
Every smooth complex projective rational threefold with vanishing
third Betti number admits a tilting bundle.
\end{conjecture}

In particular this would give tilting bundles on all smooth
complex projective toric threefolds. Indeed, the dense torus
gives rationality. The decomposition into torus orbits makes the
Hodge--Deligne polynomial a sum of terms $(uv-1)^a$, one for
each orbit of dimension $a$. For a smooth projective variety the
coefficient of $u^p v^q$ is $(-1)^{p+q}h^{p,q}$, so all
off-diagonal Hodge numbers vanish, as in the proof of
\cite[Lemma~2.5]{LZZ}.

\subsection*{Acknowledgments}
The author used AI systems in developing the mathematical arguments,
searching the literature, drafting the manuscript and reviewing
the proofs and exposition. The author takes responsibility for the
contents.

\raggedbottom

\end{document}